\documentclass{article}
\providecommand{\keywords}[1]{\textbf{Keywords:} #1}

\usepackage{graphicx}
\usepackage{amsmath}
\usepackage{amsthm}
\usepackage[numbers]{natbib}
\usepackage{nicefrac}
\usepackage[table]{xcolor}
\usepackage{lmodern}
\usepackage{hyperref}
\usepackage{authblk}
\usepackage{amsmath,amsfonts,bm}

\def\1{\bm{1}}

\DeclareMathAlphabet{\mathsfit}{\encodingdefault}{\sfdefault}{m}{sl}
\SetMathAlphabet{\mathsfit}{bold}{\encodingdefault}{\sfdefault}{bx}{n}
\DeclareMathOperator{\artanh}{artanh}

\newtheorem{assumption}{Assumption}
\newtheorem{corr}{Corollary}
\newtheorem{lemma}{Lemma}
\newtheorem{theorem}{Theorem}
\newtheorem{proposition}{Proposition}

\begin{document}

\title{Improving the lower bound on the barrier parameter}

%\subtitle{Using  the  LaTex Template}

\author[1]{Vitali Pirau}
\author[1]{Roland Hildebrand}

\affil[1]{Moscow Institute of Physics and Technology,
              141701 Dolgoprudny, Russia}
%The correct dates will be entered by the editor.

\maketitle

\begin{abstract}
We compute lower bounds on the barrier parameter for arbitrary convex cones. These allow, in particular, to bound the parameters of the family of $p$-norm cones. For some of these cones our bound is strictly better than those actually available. For the 3-dimensional $p$-norm cones the lower bound matches a conjectured upper bound.
\end{abstract}

%MSC {90C25, 65K05}

%All acknowledgements should be placed in the back of the paper after Conclusions..

\section{Introduction}
Our work is motivated by conic optimization problems over regular closed convex cones $K$ in a real vector space of dimension $n \geq 2$. In practice, such problems are solved using interior-point methods with polynomial complexity that depends on the barrier parameter $\nu$ \cite{nesterov1994interior} of the barrier used in the algorithm.

A self-concordant logarithmically homogeneous barrier on $K$ is a real-valued locally strongly convex $C^3$ function $F : K^o \rightarrow \mathbb{R}$ on the interior of the cone, satisfying
the following properties:

\begin{enumerate}\label{barrier_properties}
    \item \textbf{Self-concordance:} $F'''(x)[h,h,h] \leq 2(F''(x)[h,h])^{\nicefrac{3}{2}}$, $h$ running through the tangent space at $x$,
    \item \textbf{Barrier property:} $\lim_{x \rightarrow \partial K} F(x) = +\infty$,
    \item \textbf{Logarithmic homogeneity:} $\forall \alpha > 0, x \in K^{\circ}: \; F(\alpha x) = -\nu \log(\alpha) + F(x)$.
\end{enumerate}

The parameter $\nu$ from the third condition is called the barrier parameter. For any self-concordant barrier on a cone in dimension $n \geq 2$ we must have $\nu \geq 2$. In computational practice, barriers with small $\nu$ are preferable.

\begin{assumption} \label{Assumption1}
    Let $K \subset \mathbb R^n$, $n \geq 2$, be a regular convex cone. Let $l$ be an affine line such that the interval $I = K \cap l$ is compact and intersects the interior $K^{\circ}$ of $K$. Parameterize $I$ affinely by a variable $t \in [l,u]$ and choose an interior point $t_0 \in (l,u)$.

    Let $F: K^{\circ} \to \mathbb R$ be a logarithmically homogeneous self-concordant barrier on $K$ with parameter $\nu \geq 2$. Define the function $f = \nu^{-1}F$, the quadratic form $G = f'' - f' \otimes f'$, the symmetric cubic form 
    \begin{align*}
        C[u,v,w] &= f'''[u,v,w] - 2f''[u,v]f'[w] - 2f''[u,w]f'[v] \\
        &- 2f''[v,w]f'[u] + 4f'[u]f'[v]f'[w]
    \end{align*}
    and the number $\gamma = \frac{\nu-2}{\sqrt{\nu-1}} \geq 0$. Let $\varphi: (l,u) \to \mathbb R$ be defined as the restriction of $f$ to the interior of $I$.
\end{assumption}
    
From \cite[Theorem 2]{Hildebrand2022Projective} we get the following result.

\begin{lemma} \label{lem:SelfconcordanceInequality}
    Suppose Assumption \ref{Assumption1} holds. Then the quadratic form $G(x)$ is positive semi-definite for every $x \in K^{\circ}$, with kernel equal to the linear span of $x$. Further, we have that
    \[ |C(x)[u,v,w]| \leq 2\gamma\sqrt{G(x)[u,u] \cdot G(x)[v,v] \cdot G(x)[w,w]}
    \]
    for every triple $(u,v,w)$ of tangent vectors at every point $x \in K^{\circ}$.
\end{lemma}

\begin{proof}
    Since $C(x)[x,v,w] = 0$ and $G(x)[x,v] = 0$ for all tangent vectors $v,w$ by 1-logarithmic homogeneity of $f$, we may subtract arbitrary multiples of $x$ from the arguments $u,v,w$ and hence restrict them to a hyperplane which is transversal to $x$. On this hyperplane $G$ defines a positive definite quadratic form by \cite[Theorem 2]{Hildebrand2022Projective}.
    
    The result can be obtained by combining \cite[Theorem 2]{Hildebrand2022Projective} with the fact that a symmetric multi-linear form attains its maximum modulus over a product of unit spheres at a tuple of equal vectors \cite{BanachMultilinearForms}.
\end{proof}

From \cite[Theorem 2]{Hildebrand2022Projective} and \cite[Theorem 1]{pirau2025numerical} we get the following result (see also \cite[Lemma 3.2]{ChinesePower}, where this has been obtained by other means).

\begin{lemma} \label{lem:2dimBody}
    Suppose Assumption \ref{Assumption1} holds. Then with $p = \dot\varphi(t_0)$, $h = \ddot\varphi(t_0)$ we have $h - p^2 > 0$ and
    \[ \frac{\sqrt{h - p^2}}{\sqrt{\nu-1}} \leq \pm p + \left( \frac{u-l}{2} \pm \left( t_0 - \frac{u+l}{2} \right) \right)^{-1} \leq \sqrt{\nu-1}\sqrt{h - p^2}.
    \]
    Here the two $\pm$ are both $+$ or both $-$.
\end{lemma}

\begin{proof}
    The result \cite[Theorem 1]{pirau2025numerical} is equivalent to the claim of the lemma for the special case $l = -1$, $u = 1$. The general case can be obtained from it by an affine rescaling of $t' \in (-1,1)$ to $t = \frac{u-l}{2}t' + \frac{u+l}{2} \in (l,u)$.
\end{proof}

\section{Lower bound in dimension 3}\label{sec:planar-bound}

In this section we derive a lower bound on the barrier parameter for general cones of dimension $n = 3$. It is applicable to cones $K$ in general dimension if we consider 3-dimensional linear sections of $K$ which intersect the interior of $K$. Since every 3-dimensional cone has a barrier with parameter at most 3 \cite{hildebrand2014canonical}, a non-trivial lower bound on the parameter has to be strictly smaller than 3.

The line of proof is similar to that in \cite{ChinesePower}, albeit we derive a stronger conclusion under somewhat weaker assumptions. For the power cones, which are the primary target of \cite{ChinesePower}, the bounds are the same.

\begin{assumption} \label{assumption2}
    Let $K \subset V$ be an arbitrary regular convex cone in a 3-dimensional real vector space $V$. Let further $s_0 \in (K^*)^{\circ} \subset V^*$ be an interior point of the dual cone. Then $S = \{ x \in K \mid \langle s_0,x \rangle = 1 \}$ is a compact affine section of $K$. Extend $s_0$ to a basis $\{s_0,s_1,s_2\}$ of the dual space $V^*$. Then we may introduce affine coordinates $y,z$ on $S$ by setting $y = \langle s_1,x \rangle$, $z = \langle s_2,x \rangle$ for every $x \in S$. 

In the $(y,z)$-plane $S$ is a compact convex set with non-empty interior. Define numbers
\[ \underline{y} = \min\{ y \mid (y,z) \in S \}, \quad \overline{y} = \max\{ y \mid (y,z) \in S \},
\]
and on the interval $Y = [\underline{y},\overline{y}]$ define functions
\[ \underline{z}(y) = \min\{ z \mid (y,z) \in S \}, \quad \overline{z}(y) = \max\{ z \mid (y,z) \in S \}. 
\]
Then $\underline{z},\overline{z}$ are convex and concave, respectively, and for every interior point $y \in Y^{\circ}$ we have $\underline{z}(y) < \overline{z}(y)$. 
\end{assumption}

Let $F: K^{\circ} \to \mathbb R$ be a $\nu$-logarithmically homogeneous barrier on $K$, and let $f: S^{\circ} \to \mathbb R$ be the restriction of $\nu^{-1}F$ on the relative interior of the affine section $S$. We assume that $\nu \in [2,3]$. Then $f$ is a projectively self-concordant barrier on $S$ with parameter $\gamma = \frac{\nu-2}{\sqrt{\nu-1}}$ \cite[Theorem 2]{Hildebrand2022Projective}. This means that at every point $(y,z) \in S^{\circ}$ and for every vector $u$ tangent to $S$ we have 
\begin{equation} \label{projectiveSelfConcordance}
f'''[u,u,u] - 6f''[u,u]f'[u] + 4(f'[u])^3 \leq 2\gamma(f''[u,u] - (f'[u])^2)^{3/2},
\end{equation} 
and the expression on the right-hand side is strictly positive for every non-zero $u$.
Denote the symmetric 3-rd order tensor on the left-hand side by $C$ and the positive definite symmetric second-order tensor inside the parentheses on the right-hand side by $G$.

For every $y \in Y^{\circ}$ the function $\phi_y(z) = f(y,z)$, defined on the open interval $(\underline{z}(y),\overline{z}(y))$, is strictly convex and tends to $+\infty$ at both ends of the interval. Hence there exists a unique $\xi(y) \in (\underline{z}(y),\overline{z}(y))$ such that $f'_z(y,\xi(y)) = 0$. Let $\sigma: y \mapsto (y,\xi(y))$, $y \in Y$ define a curve in $S$.

Define further the vectors and functions
\[ \zeta(y) = f(\sigma(y)),\ v(y) = \sigma'(y) = \begin{pmatrix}
1 \\ \xi'(y)
\end{pmatrix},\ e_z = \begin{pmatrix}
    0 \\ 1
\end{pmatrix},\ h(y) = G(\sigma(y))[e_z,e_z],
\]
\[ p(y) = f'(\sigma(y))[v(y)],\ q(y) = G(\sigma(y))[v(y),v(y)],
\]
\[ c(y) = C(\sigma(y))[v(y),v(y),v(y)],\ \kappa(y) = G(\sigma(y))[e_z,e_z] = f_{zz}''(\sigma(y)).
\]

\begin{lemma}
    The first 3 derivatives of the function $\zeta: Y^{\circ} \to \mathbb R$ can be computed by
    \begin{align*}
        &\zeta'(y) = f'(y,\xi(y))[v(y)],\\ &\zeta''(y) = f''(y,\xi(y))[v(y),v(y)],\ \zeta'''(y) = f'''(y,\xi(y))[v(y),v(y),v(y)].
    \end{align*}
\end{lemma}

\begin{proof}
    Let us fix $y_0 \in Y^{\circ}$ and let $l_{y_0}$ be the line which is tangent to the curve $\sigma$ at the point $y = y_0$. Parameterize this line by the variable $y$ and define the function $\tilde\zeta(y) = f(l_{y_0}(y))$ for $y$ in a sufficiently small neighbourhood of $y_0$. 

    Then the directional derivatives of $f$ in the direction $v(y_0)$ at $\sigma(y_0)$ are precisely the derivatives of $\tilde\zeta$ at $y = y_0$. 
    
    But the line $l_{y_0}$ diverges from the curve $\sigma$ by $O((y-y_0)^2)$. The function $f$ has a zero derivative with respect to $z$ on $\sigma$, hence we get for the relevant difference that
    \[ f(l_{y_0}(y)) - f(\sigma(y)) = O((l_{y_0}(y) - \sigma(y))^2) = O((y-y_0)^4).
    \]

    Thus the first three derivatives of $\tilde\zeta$ coincide with those of $\zeta$, which proves our claim.
\end{proof}

\textit{Remark:} The claim of the lemma is not true for the 4-th derivative.

This yields the following consequence, which has been also derived in \cite{ChinesePower} in a slightly more restrictive setup by other means.

\begin{corr}
The function $\zeta$ defines a projectively self-concordant barrier on the interval $Y$ with parameter $\gamma$.
\end{corr}

\begin{proof}
    By the previous lemma, formula \eqref{projectiveSelfConcordance} at the point $\sigma(y)$ applied to the vectors $u = \pm v(y)$ yields
    \[ |\zeta''' - 6\zeta''\zeta' + 4(\zeta')^3| \leq 2\gamma(\zeta'' - (\zeta')^2)^{3/2}).
    \]
    But this is the projective self-concordance condition for $\zeta$.

    Moreover, we have $\lim_{y \to \underline{y}}\zeta(y) = \lim_{y \to \underline{y}}f(\sigma(y)) = +\infty$ by the barrier property of $F$ and the compactness of $S$. Likewise, $\zeta$ tends to $+\infty$ for $y \to \overline{y}$.
\end{proof}

This corollary yields a bound on the pair $(p(y),q(y))$.

\begin{lemma} \label{lem:pqBound}
    The functions $p(y),q(y)$ obey the bounds
    \[ \frac{\sqrt{q(y)}}{\sqrt{\nu-1}} \leq \pm p(y) + \left( \frac{\overline{y}-\underline{y}}{2} \pm \left( y - \frac{\overline{y}+\underline{y}}{2} \right) \right)^{-1} \leq \sqrt{\nu-1}\sqrt{q(y)}
    \]
    for every $y \in Y^{\circ}$. Here both $\pm$ are either $+$ or both are $-$.
\end{lemma}

\begin{proof}
    Note that $p(y) = \zeta'(y)$, $q(y) = \zeta''(y) - \zeta'(y)^2$. Then Lemma \ref{lem:2dimBody}, applied to the function $\zeta$, yields the desired conclusion. 
\end{proof}

This bound can be used to construct a bound on $h(y)$.

\begin{lemma} \label{lem:h_bounds}
    The function $h(y)$ obeys the bounds
\[ \left| \frac{d}{dy}\log\left(\sqrt{h(y)}\sqrt{(y-\underline{y})(\overline{y}-y)}\right) \right| \leq \frac{3(\nu-2)}{2\nu} \left( \frac{1}{y-\underline{y}} + \frac{1}{\overline{y} - y} \right)
\]
    on $(\underline{y},\overline{y})$.
\end{lemma}

\begin{proof}
    Following \cite{ChinesePower}, we get by virtue of $f_z'(y,\xi(y)) = 0$ and $h(y) = f_{zz}''$
\[ C(y,\xi(y))[v(y),e_z,e_z] = \nabla_vf_{zz}'' - 2f_{zz}''f'[v] = h'(y) - 2h(y)p(y),
\]
and hence by Lemma \ref{lem:SelfconcordanceInequality}
\[ |h'(y) - 2h(y)p(y)| \leq 2\gamma h(y) \cdot \sqrt{q(y)}.
\]
Dividing by $2h$ we get
\[ p(y) - \gamma \sqrt{q(y)} \leq \left(\log \sqrt{h(y)}\right)' \leq p(y) + \gamma \sqrt{q(y)}.
\]

By Lemma \ref{lem:pqBound} we have
\[ p(y) - \sqrt{\nu-1}\sqrt{q(y)} \leq - ( y - \underline{y} )^{-1}, \quad p(y) + \frac{\sqrt{q(y)}}{\sqrt{\nu-1}} \leq ( \overline{y} - y )^{-1}.
\]
Combining the inequalities with the nonnegative weights $\frac{3-\nu}{\nu}$, $\frac{2\nu-3}{\nu}$, we get
\[ p(y) + \frac{\nu-2}{\sqrt{\nu-1}}\sqrt{q(y)} \leq -\frac{3-\nu}{\nu}( y - \underline{y} )^{-1} + \frac{2\nu-3}{\nu}( \overline{y} - y )^{-1}.
\]
Likewise, we get
\[ p(y) - \gamma \sqrt{q(y)} \geq -\frac{\nu-3}{\nu}\frac{1}{\overline{y}-y}-\frac{2\nu-3}{\nu}\frac{1}{y-\underline{y}}.
\]

Consequently, we get the bounds
\[ \frac{3-\nu}{\nu}\frac{1}{\overline{y}-y}-\frac{2\nu-3}{\nu}\frac{1}{y-\underline{y}} \leq \left(\log\sqrt{h(y)}\right)' \leq \frac{2\nu-3}{\nu}\frac{1}{\overline{y}-y}-\frac{3-\nu}{\nu}\frac{1}{y-\underline{y}}.
\]
Equivalently we get the bound in the lemma.
\end{proof}

Passing to the coordinate $\tau = \artanh\frac{2y - \overline{y} - \underline{y}}{\overline{y} - \underline{y}}$, we obtain
\begin{equation} \label{muBound}
    \left| \frac{d}{d\tau}\log\left(\sqrt{h(y)}\sqrt{(y-\underline{y})(\overline{y}-y)}\right) \right| \leq \frac{3(\nu-2)}{\nu}
\end{equation} 

Integrating, we get for a fixed $y_0 \in Y^{\circ}$ and all $y_0 < y < \overline{y}$ that
\begin{align*}
    \log\sqrt{h(y)} - \log\sqrt{h(y_0)} &- \frac{2\nu-3}{\nu}\log(\overline{y}-y_0) + \frac{\nu-3}{\nu}\log(y_0-\underline{y}) \\&
    \leq -\frac{2\nu-3}{\nu}\log(\overline{y}-y)+\frac{\nu-3}{\nu}\log(y-\underline{y}),\\
    \log\sqrt{h(y)} - \log\sqrt{h(y_0)} &+ \frac{\nu-3}{\nu}\log(\overline{y}-y_0)-\frac{2\nu-3}{\nu}\log(y_0-\underline{y}) \\&\geq \frac{\nu-3}{\nu}\log(\overline{y}-y)-\frac{2\nu-3}{\nu}\log(y-\underline{y}).
\end{align*}
This yields
\[
    const \cdot (\overline{y}-y)^{1-3\nu^{-1}} \leq \sqrt{h(y)} \leq const \cdot (\overline{y}-y)^{-(2-3\nu^{-1})}
\]
and constrains the rate of growth of $\sqrt{h(y)}$ as $y \to \overline{y}$.

On the other hand, we have the following bound.

\begin{lemma} \label{lem:positiveBound}
    For every $y \in Y^{\circ}$ we have the relations
    \[ \frac{1}{\sqrt{\nu-1}} \leq \frac{\overline{z}(y)-\underline{z}(y)}{2} \cdot \sqrt{h(y)} \leq \sqrt{\nu-1}.
\]
\end{lemma}

\begin{proof}
Apply Lemma \ref{lem:2dimBody} to the interval $I_y = \{(y,z) \mid z \in [\underline{z}(y),\overline{z}(y)]\}$ at the point $(y,\xi(y))$ with tangent vector $e_z$. We obtain the inequalities
\[ \frac{\sqrt{h(y)}}{\sqrt{\nu-1}} \leq \left( \frac{\overline{z}(y)-\underline{z}(y)}{2} \pm \left( \xi(y) - \frac{\overline{z}(y)+\underline{z}(y)}{2} \right) \right)^{-1} \leq \sqrt{\nu-1}\sqrt{h}.
\]
Equivalently, we get
\[ \frac{\sqrt{\nu-1}}{\sqrt{h(y)}} \geq \frac{\overline{z}(y)-\underline{z}(y)}{2} \pm \left( \xi(y) - \frac{\overline{z}(y)+\underline{z}(y)}{2} \right) \geq \frac{1}{\sqrt{\nu-1}\sqrt{h(y)}}.
\]
Adding the inequalities for $+$ and $-$, and multiplying by $\sqrt{h}$ yields the claim of the lemma.
\end{proof}

In \cite{ChinesePower} this result has been proven for the power cone by a similar scheme.

Combining the two bounds, we obtain the following result.

\begin{theorem} \label{thm:MainLowerBound}
    Define the function
    \[ \psi(\tau) = \log\frac{\overline{z}(y) - \underline{z}(y)}{2\sqrt{(y-\underline{y})(\overline{y}-y)}}
    \]
    where $\tau \in \mathbb R$ and $y \in (\underline{y},\overline{y})$ are linked by the bijective relation $\tau = \artanh\frac{2y - \underline{y} - \overline{y}}{\overline{y} - \underline{y}}$.

    Then for arbitrary $\tau_1 \not= \tau_2$ we have the bound
    \[ \frac{|\psi(\tau_1)-\psi(\tau_2)|-\log(\nu-1)}{|\tau_2 - \tau_1|} \leq \frac{3(\nu-2)}{\nu}.
    \]

    In particular, we have
    \[ \lim\sup_{\tau \to \pm\infty}\frac{|\psi(\tau)|}{|\tau|} \leq \frac{3(\nu-2)}{\nu}.
    \]
\end{theorem}

\begin{proof}
    Set $\mu(\tau) = \log\left(\sqrt{h(y)(\overline{y}-y)(y-\underline{y})}\right)$. Then $|\dot\mu| \leq \frac{3(\nu-2)}{\nu}$ by \eqref{muBound}. On the other hand, taking the logarithm of the bound in Lemma \ref{lem:positiveBound}, we get
    \[ -\frac12\log(\nu-1) \leq \psi(\tau) + \mu(\tau) \leq \frac12\log(\nu-1).
    \]
    Hence $\mu(\tau)$ is bounded by
    \[ -\psi(\tau)-\frac12\log(\nu-1) \leq \mu(\tau) \leq -\psi(\tau)+\frac12\log(\nu-1).
    \]

    But then for arbitrary $\tau_1,\tau_2$ we get that
    \begin{align*}
        &(-\psi(\tau_2)-\frac12\log(\nu-1)) - (-\psi(\tau_1)+\frac12\log(\nu-1)) = \\&\psi(\tau_1)-\psi(\tau_2)-\log(\nu-1) \leq \\&\mu(\tau_2) - \mu(\tau_1) \leq \\&\frac{3(\nu-2)}{\nu}|\tau_2 - \tau_1|.
    \end{align*}
    Exchanging the roles of $\tau_1,\tau_2$ yields the claim in the theorem.
\end{proof}

In particular, we get the following bound.

\begin{corr}
    Assume the notations of Assumption \ref{assumption2}. Suppose that $p > 2$ and
    \[ \lim\sup_{y \to \overline{y}}\frac{\overline{z}(y) - \underline{z}(y)}{(\overline{y} - y)^{1/p}} > 0.
    \]
    Then a self-concordant barrier on $K$ must have a parameter $\nu \geq \frac{3p}{p+1}$.
\end{corr}

\begin{proof}
    Assume the conditions of the corollary. Let $y_k \to \overline{y}$ be a sequence of points such that $\frac{\overline{z}(y_k) - \underline{z}(y_k)}{(\overline{y}-y_k)^{1/p}} \geq \beta > 0$. The corresponding values of $\tau$ obey $\tau_k = -\frac12\log(\overline{y}-y_k) + O(1)$. Then we have for large enough $k$
    \begin{align*}
        \frac{\psi(\tau_k)}{\tau_k} &= \frac{\log\frac{\overline{z}(y_k) - \underline{z}(y_k)}{\sqrt{\overline{y}-y_k}} + O(1)}{-\frac12\log(\overline{y}-y_k) + O(1)} = \frac{\log(\overline{z}(y_k) - \underline{z}(y_k)) - \frac12\log(\overline{y}-y_k) + O(1)}{-\frac12\log(\overline{y}-y_k) + O(1)} \\ &\geq \frac{\frac1p\log(\overline{y}-y_k) - \frac12\log(\overline{y}-y_k) + O(1)}{-\frac12\log(\overline{y}-y_k) + O(1)} \to 1 - \frac{2}{p}.
    \end{align*} 
    By Theorem \ref{thm:MainLowerBound} we obtain
    \[ 1 - \frac{2}{p} \leq \lim_{k \to +\infty}\frac{\psi(\tau_k)}{\tau_k} \leq \frac{3(\nu-2)}{\nu},
    \]
    which leads to the claim of the corollary.
\end{proof}

\begin{corr}
    Assume the notations of Assumption \ref{assumption2}. Suppose that $1 \leq p < 2$ and
    \[ \lim\inf_{y \to \overline{y}}\frac{\overline{z}(y) - \underline{z}(y)}{(\overline{y} - y)^{1/p}} < +\infty.
    \]
    Then a self-concordant barrier on $K$ must have a parameter $\nu \geq \frac{3p}{2p-1}$.
\end{corr}

\begin{proof}
    Assume the conditions of the corollary. Let $y_k \to \overline{y}$ be a sequence of points such that $\frac{\overline{z}(y_k) - \underline{z}(y_k)}{(\overline{y}-y_k)^{1/p}} \leq \beta \in \mathbb R_+$. The corresponding values of $\tau$ obey $\tau_k = -\frac12\log(\overline{y}-y_k) + O(1)$. Then we have for large enough $k$
    \begin{align*}
        -\frac{\psi(\tau_k)}{\tau_k} &= -\frac{\log\frac{\overline{z}(y_k) - \underline{z}(y_k)}{\sqrt{\overline{y}-y_k}} + O(1)}{-\frac12\log(\overline{y}-y_k) + O(1)} \\ &= -\frac{\log(\overline{z}(y_k) - \underline{z}(y_k)) - \frac12\log(\overline{y}-y_k) + O(1)}{-\frac12\log(\overline{y}-y_k) + O(1)} \\ &\geq -\frac{\frac1p\log(\overline{y}-y_k) - \frac12\log(\overline{y}-y_k) + O(1)}{-\frac12\log(\overline{y}-y_k) + O(1)} \to - \left( 1 - \frac{2}{p} \right).
    \end{align*} 
    By Theorem \ref{thm:MainLowerBound} we obtain
    \[ - 1 + \frac{2}{p} \leq \lim_{k \to +\infty}\frac{\psi(\tau_k)}{\tau_k} \leq \frac{3(\nu-2)}{\nu},
    \]
    which leads to the claim of the corollary.
\end{proof}

Thus the closer $\nu$ is to 2, the closer the decline rate of $\overline{z}(y) - \underline{z}(y)$ must be to $(\overline{y} - y)^{1/2}$.

In particular, if a compact planar section of a three-dimensional regular
cone has width
\[
 \overline{z}(y) - \underline{z}(y)\asymp(\overline{y}-y)^\beta,
 \qquad 0\leq\beta\leq1,
\]
then every barrier parameter on that cone satisfies
\begin{equation}\label{eq:boundary-exponent-bound}
 \nu\geq
 \max\left\{\frac3{1+\beta},\frac3{2-\beta}\right\}
 =\frac3{1+\min\{\beta,1-\beta\}}.
\end{equation}
This yields the lower bound on the parameter of the 3-dimensional power cone obtained in \cite{ChinesePower}.

\section{Inequalities in higher dimensions}\label{sec:multidimensional}
The construction in Section~\ref{sec:planar-bound} can be
generalized. The curve of minima can be made a
manifold of minima, and the scalar transversal part of the Hessian can become a matrix. We shall now derive generalized inequalities which in the next section allow to bound the barrier of the $p$-norm cones.

Fix integers $k,m\geq1$ and a compact convex body
$S\subset\mathbb R^k\times\mathbb R^m$ with nonempty interior, with
coordinates denoted by $(y,z)$.

Let $\pi(y,z)$ denote the coordinate projection $(y,z) \mapsto y$ and write
\[
 P=\pi[S];\qquad
 S_y=\{z:(y,z)\in S\},\quad y\in P^\circ.
\]
We will call $S_y$ a fibre.
Interiors are taken in the displayed coordinate spaces.  For a convex
body we have $\pi[S^\circ]=P^\circ$. For $y\in P^\circ$ define
$S_y^\circ=\{z:(y,z)\in S^\circ\}$.
Since $f$ is strictly convex and diverges on the boundary of the bounded
fibre, there is a unique minimizer and related objects
\begin{equation*}
 \xi(y)=\mathop{\rm argmin}_{z\in S_y^\circ} f(y,z),
 \qquad g(y)=f(y,\xi(y)),\qquad H(y)=f_{zz}(y,\xi(y)).
\end{equation*}

\begin{proposition}[Partial minimization on a compact section]
\label{prop:partial-minimum}
The map $\xi$ is $C^2$, the function $g$ is $C^3$, and $g$ is a
projectively self-concordant barrier on $P$ with the same parameter
$\gamma$.  At a point of the graph of $\xi$,
\[
 D\xi=-H^{-1}f_{zy},\qquad
 g_{yy}=f_{yy}-f_{yz}H^{-1}f_{zy},
 \]
 \begin{equation}
      Q:=g_{yy}-g_yg_y^{\mathsf T}
 =G_{yy}-G_{yz}H^{-1}G_{zy}\succ0.\label{eq:projective-schur}
\end{equation}
For $a\in\mathbb R^k$ and $b\in\mathbb R^m$, define the tangential and vertical vectors
\[
 v_a=(a,D\xi\,a),\qquad w_b=(0,b).
\]
Then
\begin{equation}\label{eq:horizontal-orthogonality}
 df[w_b]=0,\qquad f''[v_a,w_b]=G[v_a,w_b]=0,
 \qquad G[V_a,V_a]=Q[a,a].
\end{equation}
\end{proposition}

\begin{proof}
The regularity, derivative identities and Schur-complement formula are
the partial-minimization identities of
\cite[Lemma~3.1 and its proof]{ChinesePower}.  Applying these identities
to $G$ and $C$ gives \eqref{eq:projective-schur} and \eqref{eq:horizontal-orthogonality}.
\end{proof}

\begin{proposition}[Matrix form of the mixed cubic estimate from \cite{ChinesePower}]
\label{prop:matrix-transport}
Under the preceding hypotheses, for every $a\in\mathbb R^k$,
\begin{equation}\label{eq:matrix-transport}
 -2\gamma\sqrt{Q[a,a]}\,H
 \preceq D_aH-2\,dg[a]H
 \preceq2\gamma\sqrt{Q[a,a]}\,H.
\end{equation}
\end{proposition}

\begin{proof}
For a fixed vertical vector $b$, differentiation along the graph and
\eqref{eq:horizontal-orthogonality} give
\[
 C[v_a,w_b,w_b]
 =b^{\mathsf T}(D_aH-2\,dg[a]H)b.
\]
The mixed projective cubic estimate bounds the absolute value of this expression by $2\gamma\sqrt{Q[a,a]}\,b^{\mathsf T}Hb$.
Since $b$ is arbitrary, this is precisely
\eqref{eq:matrix-transport}.
\end{proof}

To estimate the Hessian on a fibre without knowing the position of the
minimizer, let
\[
 E_H=\{v\in\mathbb R^m:v^{\mathsf T}Hv\leq1\},\qquad
 D_y=\tfrac12(S_y-S_y).
\]
Here $S_y-S_y=\{z-z':z,z'\in S_y\}$, and $D_y$ is the
centrally symmetric difference body of the fibre.  Thus $E_H$ and
$D_y$ are both subsets of the vertical space $\mathbb R^m$.

\begin{proposition}[Ellipsoidal bounds on a fibre]
\label{prop:fibre-ellipsoids}
For every $y\in P^\circ$,
\begin{equation}\label{eq:fibre-ellipsoids}
 (\nu-1)^{-1/2}E_H\subseteq D_y\subseteq(\nu-1)^{1/2}E_H.
\end{equation}
If $\ell\in\mathbb R^m$ represents a covector and
$w_y(\ell)=\max_{z\in S_y}\ell^{\mathsf T}z-
\min_{z\in S_y}\ell^{\mathsf T}z =: M_\ell-m_\ell$ is the width of the fibre in the covector
direction $\ell$, then
\begin{equation}\label{eq:fibre-width}
 \frac2{\sqrt{\nu-1}}\sqrt{\ell^{\mathsf T}H^{-1}\ell}
 \leq w_y(\ell)\leq
 2\sqrt{\nu-1}\sqrt{\ell^{\mathsf T}H^{-1}\ell}.
\end{equation}
In particular, for a Euclidean ball fibre
$S_y=c(y)+R(y)B_2^m$ we get
\begin{equation}\label{eq:ball-fibre-hessian}
 \frac{1}{(\nu-1) R(y)^2}I_m\preceq H(y)
 \preceq\frac{\nu-1}{R(y)^2}I_m,
\end{equation}
where $I_m$ is the identity matrix on $\mathbb R^m$.
\end{proposition}

\begin{proof}
Fix $y\in P^\circ$ and abbreviate $\xi=\xi(y)$ and $H=H(y)$.

For $b\in\mathbb R^m\setminus\{0\}$, let the chord through $\xi$
in direction $b$ have endpoints $\xi-s_-b$ and $\xi+s_+b$, with
$s_-,s_+>0$.  The restriction
$t\mapsto f(u,\xi+tb)$ is defined for $-s_-<t<s_+$; its first
derivative at $t=0$ is zero and its second derivative is
$b^{\mathsf T}Hb$.  The chord estimate
\cite[Lemma~3.2]{ChinesePower} (see also Lemma \ref{lem:2dimBody}) therefore gives
\[
 \frac1{\sqrt{\nu-1}\sqrt{b^{\mathsf T}Hb}}
 \leq s_\pm\leq
 \frac{\sqrt{\nu-1}}{\sqrt{b^{\mathsf T}Hb}}.
\]
These bounds hold on every ray from $\xi$.  More explicitly, if
$v\ne0$ satisfies $v^{\mathsf T}Hv\leq(\nu-1)^{-1}$, apply the lower
bound with $b=v$ to get $s_+\geq1$, hence $\xi+v\in S_y$.
Conversely, if $\xi+v\in S_y$ and $v\ne0$, then $s_+\geq1$ in
that direction, and the upper bound gives
$v^{\mathsf T}Hv\leq(\nu-1)$.  The case $v=0$ is immediate.  Thus
\[
 \xi+(\nu-1)^{-1/2}E_H\subseteq S_y
 \subseteq\xi+(\nu-1)^{1/2}E_H.
\]
For every $t>0$
\[
 \tfrac12\bigl((\xi+tE_H)-(\xi+tE_H)\bigr)
 =\tfrac t2(E_H-E_H)=tE_H.
\]
Taking half-differences in both preceding inclusions therefore yields
\eqref{eq:fibre-ellipsoids}.

We prove both inequalities of \eqref{eq:fibre-width} separately.  Throughout this derivation $y$ is fixed.  

For every $d\in D_y$, the definition of $D_y$ supplies
$z,z'\in S_y$ such that $d=(z-z')/2$. Therefore,
\[
 \max_{d\in D_y}\ell^{\mathsf T}d=\frac12w_y(\ell).
\]
Set
\[
 q=H^{-1}\ell,\qquad
 r=\sqrt{\ell^{\mathsf T}H^{-1}\ell}.
\]
Since $\ell\ne0$, we have $q\ne0$, $Hq=\ell$, and
\[
 r^2=\ell^{\mathsf T}q=q^{\mathsf T}Hq>0.
\]
For an arbitrary $v\in\mathbb R^m$, put
$a=\ell^{\mathsf T}v/r^2$.  Expanding a nonnegative quadratic
form, and using $v^{\mathsf T}Hq=\ell^{\mathsf T}v$ and
$q^{\mathsf T}Hq=r^2$, gives
\begin{align*}
    0\leq&(v-aq)^{\mathsf T}H(v-aq)
 =v^{\mathsf T}Hv-2a\ell^{\mathsf T}v+a^2r^2
 =\\&v^{\mathsf T}Hv
   -2\frac{(\ell^{\mathsf T}v)^2}{r^2}
   +\frac{(\ell^{\mathsf T}v)^2}{r^2}
 =v^{\mathsf T}Hv-\frac{(\ell^{\mathsf T}v)^2}{r^2}.
\end{align*}
Multiplying by $r^2>0$ and taking nonnegative square roots yields
\[
 |\ell^{\mathsf T}v|\leq r\sqrt{v^{\mathsf T}Hv}.
\]
Consequently, for every $v\in E_H$,
\[
 \ell^{\mathsf T}v
 \leq|\ell^{\mathsf T}v|
 \leq r\sqrt{v^{\mathsf T}Hv}\leq r.
\]
To prove attainment of this upper bound, define
\[
 v_* =\frac q r
      =\frac{H^{-1}\ell}{\sqrt{\ell^{\mathsf T}H^{-1}\ell}}.
\]
Direct substitution gives both required identities:
\[
 v_*^{\mathsf T}Hv_*
 =\frac{q^{\mathsf T}Hq}{r^2}=1,
 \qquad
 \ell^{\mathsf T}v_*
 =\frac{\ell^{\mathsf T}q}{r}
 =\frac{r^2}{r}=r.
\]
Thus $v_*\in E_H$ and
\[
 \max_{v\in E_H}\ell^{\mathsf T}v
 =r=\sqrt{\ell^{\mathsf T}H^{-1}\ell}.
\]
We have $v_*\in E_H$.  The left inclusion in
\eqref{eq:fibre-ellipsoids} therefore places the point
\[
 d_* =(\nu-1)^{-1/2}v_*
 \quad\hbox{in}\quad D_y.
\]
Membership in $D_y$ means precisely that there exist points
$a_*,b_*\in S_y$ with $d_*=(a_*-b_*)/2$.
Because $M_\ell\geq\ell^{\mathsf T}a_*$ and
$m_\ell\leq\ell^{\mathsf T}b_*$, we obtain
\begin{align}\label{w_lower}
 w_y(\ell)
=M_\ell-m_\ell\geq\ell^{\mathsf T}a_*-\ell^{\mathsf T}b_*=2\ell^{\mathsf T}d_*
 =\frac2{\sqrt{\nu-1}}\ell^{\mathsf T}v_*
 =\frac{2r}{\sqrt{\nu-1}}.
\end{align}
The points $a_*,b_*$ need not be the extremal points $z_+,z_-$.

The right inclusion in \eqref{eq:fibre-ellipsoids} gives
$d_0\in(\nu-1)^{1/2}E_H$. This
is equivalent to
\[
 e_0=(\nu-1)^{-1/2}d_0\in E_H.
\]
We conclude
\begin{equation}\label{w_ypper}
w_y(\ell)
 =2\ell^{\mathsf T}d_0
 =2\sqrt{\nu-1}\,\ell^{\mathsf T}e_0
 \leq2\sqrt{\nu-1}\,r.
\end{equation}
 
Combining \eqref{w_lower} and \eqref{w_ypper} gives
\[
 \frac2{\sqrt{\nu-1}}\sqrt{\ell^{\mathsf T}H^{-1}\ell}
 \leq w_y(\ell)\leq
 2\sqrt{\nu-1}\sqrt{\ell^{\mathsf T}H^{-1}\ell},
\]
which is exactly \eqref{eq:fibre-width}.

\emph{The Euclidean ball case.}
Write $R=R(y)>0$.  If $S_y=c(y)+RB_2^m$, then
$D_y=RB_2^m$ and $w_y(\ell)=2R\|\ell\|_2$.  Substitution in
\eqref{eq:fibre-width} and division by $2$ give
\[
 (\nu-1)^{-1/2}\sqrt{\ell^{\mathsf T}H^{-1}\ell}
 \leq R\|\ell\|_2
 \leq(\nu-1)^{1/2}\sqrt{\ell^{\mathsf T}H^{-1}\ell}.
\]
Squaring the two nonnegative inequalities and rearranging yields,
for every $\ell\in\mathbb R^m$,
\[
 \frac{R^2}{(\nu-1)}\|\ell\|_2^2
 \leq\ell^{\mathsf T}H^{-1}\ell
 \leq(\nu-1) R^2\|\ell\|_2^2.
\]
Equivalently,
\[
 \frac{R^2}{(\nu-1)}I_m\preceq H^{-1}\preceq(\nu-1) R^2 I_m.
\]
The eigenvalues of $H$ are the reciprocals of those of $H^{-1}$,
so they lie between $((\nu-1) R^2)^{-1}$ and $(\nu-1)/R^2$.
This proves \eqref{eq:ball-fibre-hessian}.
\end{proof}

Proposition~\ref{prop:fibre-ellipsoids} also applies when there are
no retained coordinates ($k=0$).  In that case take a single compact
convex body $S\subset\mathbb R^m$, let $\xi$ minimize its
projectively self-concordant barrier $f$, and put
$H=f''(\xi)$ and $D=\tfrac12(S-S)$.  The same proof uses only the
chords through $\xi$ and gives
$(\nu-1)^{-1/2}E_H\subseteq D\subseteq(\nu-1)^{1/2}E_H$ and the
corresponding width estimates.

\section{Bounds on the parameter of the \texorpdfstring{$p$}{p}-norm cone}\label{sec:pnorm}

For an integer $d\geq2$ and $1<p<\infty$, denote
\[
 \|x\|_p=\left(\sum_{i=1}^d|x_i|^p\right)^{1/p},\qquad
 B_p^d=\{x\in\mathbb R^d:\|x\|_p\leq1\}.
\]
Define
\[
 \mathcal P_{p,d}=\{(t,x)\in\mathbb R\times\mathbb R^d:
                         t\geq\|x\|_p\},\qquad
 c_p=\min\{p^{-1},1-p^{-1}\}.
\]
Throughout this section $F$ denotes an arbitrary
$\nu$-logarithmically homogeneous self-concordant barrier on
$\mathcal P_{p,d}$. We write $\nu_{\rm opt}(\mathcal P_{p,d})$ for
the infimum of all such parameters. 

\begin{theorem}\label{thm:pnorm-lower}
Every $\nu$-logarithmically homogeneous self-concordant barrier on
$\mathcal P_{p,d}$ satisfies
\begin{equation}\label{eq:pnorm-ph}
 \begin{aligned}
 \nu\geq b_p&:=\frac{3}{1+c_p}
 =\max\left\{\frac{3p}{p+1},\frac{3p}{2p-1}\right\}\\
 &=\begin{cases}
       \dfrac{3p}{2p-1},&1<p\leq2,\\[3pt]
       \dfrac{3p}{p+1},&2\leq p<\infty.
   \end{cases}
 \end{aligned}
\end{equation}
\end{theorem}

\begin{proof}
Restrict the barrier to the three-dimensional linear subspace
$x_3=\cdots=x_d=0$. This subspace meets the interior of the cone, so its
restriction is a barrier on $\mathcal P_{p,2}$. Preservation of the parameter  under linear restriction is in
\cite[Proposition~2.3.3(i)]{nesterov1994interior}.
The affine section $t=1$ is
\[
 S_p=\{(y,z):|y|^p+|z|^p\leq1\}.
\]
Its vertical width is
\[
 w(y)=2(1-|y|^p)^{1/p},\qquad -1<y<1.
\]
Writing $\delta=1-y$ and using the Taylor expansion at $y=1$ gives
\[
 1-(1-\delta)^p=p\delta+O(\delta^2),\qquad
 w(1-\delta)=2p^{1/p}\delta^{1/p}(1+O(\delta)).
\]
In particular, this is a two-sided power asymptotic, with exponent
$\beta=1/p$. If $\nu\geq3$, \eqref{eq:pnorm-ph} is immediate. Otherwise,
\eqref{eq:boundary-exponent-bound} applies and yields the result.
\end{proof}

\subsection{Comparison with the earlier explicit sectional bound}

An earlier lower bound for $\mathcal P_{p,2}$
\cite[Corollary~7.2]{Hildebrand2013LowerBound} is
\begin{equation}\label{eq:pnorm-hildebrand}
 \nu\geq b_H(c):=1+\frac{1+\eta^c}{1+\eta^{1-c}},\qquad c=c_p,
\end{equation}
where, for $0<c<1/2$, $\eta\in(0,1)$ is the solution of
\begin{equation}\label{eq:pnorm-hildebrand-root}
 (1-2c)\eta^{1-c}+(1-c)\eta^{1-2c}-c=0.
\end{equation}
The endpoint values are understood by continuous extension:
$b_H(1/2)=2$ and $b_H(0)=3$. Restricting to two norm coordinates extends
this bound to every $d\geq2$.

\begin{proposition}\label{prop:pnorm-improves-hildebrand}
For $0<c<1/2$,
\[
 b_H(c)<\frac3{1+c}.
\]
Thus \eqref{eq:pnorm-ph} strictly improves
\eqref{eq:pnorm-hildebrand} for every $p\in(1,\infty)\setminus\{2\}$.
\end{proposition}

\begin{proof}
We prove the stronger assertion
\[
 1+\frac{1+s^c}{1+s^{1-c}}<\frac3{1+c},\qquad 0\leq s\leq1.
\]
After clearing the positive denominators this is equivalent to
\[
 (1+c)s^c-(2-c)s^{1-c}<1-2c.
\]
The expression on the left attains its maximum at the unique interior
critical point $s_0$ satisfying
\[
 s_0^{1-2c}=\frac{c(1+c)}{(1-c)(2-c)}.
\]
At this point its value is
\[
 (1-2c)\frac{1+c}{1-c}s_0^c.
\]
It remains to show that $\frac{1+c}{1-c}s_0^c<1$. Define
\[
 J(c)=c\log\frac{c}{2-c}
      +(1-c)\log\frac{1+c}{1-c}.
\]
Then
\[
 \log\left(\frac{1+c}{1-c}s_0^c\right)=\frac{J(c)}{1-2c},
 \qquad J(0+)=J(1/2)=0,
\]
and direct differentiation gives
\[
 J''(c)=
 \frac{4(1-2c)(c^2-c+1)}
 {c(2-c)^2(1-c)(1+c)^2}>0,
 \qquad 0<c<1/2.
\]
Strict convexity implies $J(c)<0$ between its two zero endpoint values.
This proves the assertion and, in particular, its specialization to
$s=\eta$ from \eqref{eq:pnorm-hildebrand-root}.
\end{proof}

\paragraph{Chares's conjecture.}\label{para:chares-conjecture}
The value in \eqref{eq:pnorm-ph} was proposed by Chares as the
parameter of a suitably \emph{scaled} universal barrier on the 3-dimensional $p$-norm cone, on the basis
of numerical experiments
\cite[Section~3.2.3, pp.~105--107]{chares2009cones}.
Let $U_p$ denote the unscaled universal barrier of the
three-dimensional cone $\mathcal P_{p,2}$, with
$U_p(\lambda t,\lambda x)=U_p(t,x)-3\log\lambda$ for $\lambda>0$.
Chares proposes the function $\kappa(p)U_p$, where
\[
 \kappa(p)=
 \begin{cases}
  p/(2p-1),&1<p\leq2,\\
  p/(p+1),&2\leq p<\infty.
 \end{cases}
\]
Its logarithmic-homogeneity degree is therefore $3\kappa(p)=b_p$.
The conjecture concerns self-concordance of this particular scaled
function.  Theorem~\ref{thm:pnorm-lower} proves the necessary inequality
$\nu\geq b_p$ for every barrier. The conjecture hence implies that the scaled universal barrier is optimal on the 3-dimensional $p$-norm cone.

\subsection{A dimension-dependent consequence of the fibre estimate}
\label{subsec:pnorm-dimensional-geometry}

The multidimensional fibre estimate also yields a lower bound that
depends explicitly on the number of norm coordinates.  Define
\[
 \delta_p=\left|\frac1p-\frac12\right|.
\]
The result below uses the entire $d$-dimensional affine section, rather
than a three-dimensional conic restriction.

Let $I_d$ denote the $d\times d$ identity matrix and
$\operatorname{tr}H=\sum_i H_{ii}$ the trace.
\begin{proposition}\label{prop:pnorm-dimensional-geometry}
Every barrier on $\mathcal P_{p,d}$ satisfies
\begin{equation}\label{eq:pnorm-dimensional-geometry}
 \nu\geq 1+d^{\delta_p}.
\end{equation}
\end{proposition}

\begin{proof}
Put $B_p^d=\{x:\|x\|_p\leq1\}$ and
$f(x)=\nu^{-1}F(1,x)$ on its interior.  Since the section is compact
and $f$ tends to $+\infty$ at its boundary, $f$ has a unique minimizer
$\xi$.  
Apply the fibre comparison of
Proposition~\ref{prop:fibre-ellipsoids} with the whole section as
the fibre. Since $B_p^d$ is centrally
symmetric and convex, its difference body is itself,
$\tfrac12(B_p^d-B_p^d)=B_p^d$.  Thus
\begin{equation}\label{eq:pnorm-ellipsoid-sandwich}
 \rho^{-1/2}E_H\subseteq B_p^d\subseteq\rho^{1/2}E_H.
\end{equation}

For $v\ne0$, the right inclusion applied to
$v/\|v\|_p\in B_p^d$ gives
$v^{\mathsf T}Hv\leq\rho\|v\|_p^2$.
For the other direction, the vector
$v/(\sqrt\rho\sqrt{v^{\mathsf T}Hv})$ belongs to
$\rho^{-1/2}E_H$, hence to $B_p^d$, and therefore
$\|v\|_p\leq\sqrt\rho\sqrt{v^{\mathsf T}Hv}$.
Including $v=0$, these two inequalities give
\begin{equation}\label{eq:pnorm-quadratic-comparison}
 \rho^{-1}\|v\|_p^2
 \leq v^{\mathsf T}Hv\leq\rho\|v\|_p^2,
 \qquad v\in\mathbb R^d.
\end{equation}
Let $e_1,\ldots,e_d$ be the standard basis of $\mathbb R^d$,
and let $\operatorname{tr}H=\sum_{i=1}^d H_{ii}$ denote the trace.
Applying this estimate to $e_i$ and summing gives
\begin{equation}\label{eq:pnorm-coordinate-trace}
 \frac d\rho\leq\operatorname{tr}H\leq\rho d.
\end{equation}
For a sign vector $\varepsilon\in\{-1,1\}^d$ one has
$\|\varepsilon\|_p^2=d^{2/p}$. In the uniform average over all
$2^d$ sign vectors, the products $\varepsilon_i\varepsilon_j$ have
mean $0$ when $i\ne j$ and mean $1$ when $i=j$. Thus
\[
 2^{-d}\sum_{\varepsilon\in\{-1,1\}^d}
       \varepsilon^{\mathsf T}H\varepsilon
 =\sum_{i,j=1}^d H_{ij}
       \left(2^{-d}\sum_{\varepsilon\in\{-1,1\}^d}
                      \varepsilon_i\varepsilon_j\right)
 =\operatorname{tr}H.
\]
Averaging \eqref{eq:pnorm-quadratic-comparison} over these vectors
therefore yields
\begin{equation}\label{eq:pnorm-sign-trace}
 \frac{d^{2/p}}\rho\leq\operatorname{tr}H
          \leq\rho d^{2/p}.
\end{equation}
Combining \eqref{eq:pnorm-coordinate-trace} and
\eqref{eq:pnorm-sign-trace},
\[
 \frac{\max\{d,d^{2/p}\}}\rho
 \leq\operatorname{tr}H
 \leq\rho\min\{d,d^{2/p}\}.
\]
Consequently,
\[
 \rho^2\geq d^{|1-2/p|}=d^{2\delta_p}.
\]
Taking the positive square root proves
$\nu-1\geq d^{\delta_p}$.
\end{proof}

For $p=2$, \eqref{eq:pnorm-dimensional-geometry} gives the exact
Lorentz-cone lower bound $2$.  For fixed $p\ne2$, it grows with $d$.
For example, when $p=4$, the two elementary estimates are
\[
 \nu\geq\max\left\{\frac{12}{5},\ 1+d^{1/4}\right\};
\]
the second term already exceeds the first at $d=4$.
For $p=1$ or $p=\infty$ the same ellipsoidal argument, with
$1/\infty=0$, gives $1+\sqrt d$; the known exact parameter is
$d+1$, as recalled below.

\subsection{Comparison with known dimension-dependent bounds}

For $p\ne2$, set
\[
 p_\ast=\max\left\{p,\frac{p}{p-1}\right\}>2,\qquad
 \delta_p=\left|\frac1p-\frac12\right|=\frac12-\frac1{p_\ast}.
\]
Applying Legendre duality first when $p<2$ allows us to use the results
for the $\ell_{p_\ast}^d$ ball without changing the cone parameter. Bubeck,
Cohen, Lee and Li prove, without a symmetry assumption,
\begin{equation}\label{eq:pnorm-bcll}
 \nu=\Omega\bigl(d^{1-2/p_\ast}\bigr),\qquad
 \nu\geq
 \frac{d^{1/p_\ast}}{(C_0 p_\ast\log d)^{p_\ast/(p_\ast-2)}},
\end{equation}
for an absolute constant $C_0>0$; see
\cite[Lemma~11 and Theorem~5]{BubeckCohenLeeLi2018}. More explicitly, the displayed
estimates in the proof of their Lemma~11 give
\begin{equation}\label{eq:pnorm-bcll-explicit}
 \nu\geq\frac{d^{1-2/p_\ast}}{16\log2}.
\end{equation}
Indeed, their lower estimate is $d^{1-2/p_\ast}/16$ for the expected barrier
increase at norm $1/2$, and their Theorem~4(1) bounds this increase by
$\nu\log2$.

Combining the independent lower bounds gives the following explicit
form of the comparison:
\begin{equation}\label{eq:pnorm-combined}
  \nu\geq\max\Biggl\{
   \frac3{1+c_p},\quad 1+d^{\delta_p},\quad
   \frac{d^{2\delta_p}}{16\log2},\quad \frac{d^{1/p_\ast}}
      {(C_0 p_\ast\log d)^{p_\ast/(p_\ast-2)}}
   \Biggr\}.
\end{equation}
The term $1+d^{\delta_p}$ has been derived here from the
multidimensional fibre geometry. The explicit published term
$d^{2\delta_p}/(16\log2)$ has twice its power of $d$ and eventually
dominates it for every fixed $p\ne2$. The geometric term can nevertheless
be stronger in moderate dimensions because of its explicit constant.
For example, for $p=4$ and $d=256$, the geometric estimate is $5$,
whereas \eqref{eq:pnorm-bcll-explicit} is approximately $1.443$.
This numerical comparison concerns only the explicit term
\eqref{eq:pnorm-bcll-explicit}. The separate Theorem~5 estimate contains
the unspecified absolute constant $C_0$ which is not numerically evaluated.
Under the additional condition
\[
 F(t,x_1,\ldots,x_d)=F(t,|x_1|,\ldots,|x_d|),
\]
the stronger result
\cite[Theorem~3]{BubeckCohenLeeLi2018} yields
\[
 \nu\geq\frac{d}{(C_0 p_\ast\log d)^{p_\ast/(p_\ast-2)}}.
\]
The condition is preserved by cone duality, so the conjugate-exponent
formulation is valid here as well. This near-linear estimate belongs
to the symmetry-restricted class, it is not claimed for arbitrary
barriers.

For completeness, the known exact special cases and the general
existence bound are
\[
 \nu_{\mathrm{opt}}(\mathcal P_{2,d})=2,\qquad
 \nu_{\mathrm{opt}}(\mathcal P_{1,d})
 =\nu_{\mathrm{opt}}(\mathcal P_{\infty,d})=d+1,
 \qquad
 \nu_{\mathrm{opt}}(\mathcal P_{p,d})\leq d+1.
\]
The first equality is the standard Lorentz-cone result. The second is
\cite[Corollary~6.2]{Hildebrand2013LowerBound} for $p=\infty$, together
with Legendre duality for $p=1$. The last inequality follows from the
canonical-barrier construction for a cone of dimension $d+1$
\cite{hildebrand2014canonical}. In particular, the limiting value $3$
of \eqref{eq:pnorm-ph} as $p\to1$ or $p\to\infty$ captures the correct
endpoint parameter only when $d=2$.

\bibliographystyle{plain}
\bibliography{bibliography}
\end{document}